\documentclass[12pt,leqno]{amsart}
\usepackage[a4paper,margin=28mm]{geometry}
\usepackage[T1]{fontenc}
\usepackage{lmodern}
\usepackage{amsmath,amssymb,amsthm}
\usepackage{array,enumitem,microtype}
\usepackage{tikz,tikz-cd}
\usepackage[hidelinks]{hyperref}

\hypersetup{
  pdftitle={Projectivization of complete toric threefolds and flip graphs of tetrahedralizations},
  pdfauthor={Osamu Fujino and Hiroshi Sato}
}

\newtheorem{theorem}{Theorem}[section]
\newtheorem{proposition}[theorem]{Proposition}
\newtheorem{corollary}[theorem]{Corollary}
\newtheorem{lemma}[theorem]{Lemma}
\newtheorem{conjecture}[theorem]{Conjecture}
\theoremstyle{definition}
\newtheorem{definition}[theorem]{Definition}
\newtheorem{remark}[theorem]{Remark}
\theoremstyle{plain}
\numberwithin{equation}{section}
\newcommand{\Q}{\mathbb Q}
\newcommand{\R}{\mathbb R}
\newcommand{\Z}{\mathbb Z}
\newcommand{\cone}{\operatorname{Cone}}
\newcommand{\conv}{\operatorname{conv}}
\DeclareMathOperator{\aff}{aff}
\DeclareMathOperator{\starop}{star}
\DeclareMathOperator{\linkop}{link}

\title[Toric threefolds and flip graphs]{Projectivization of complete toric threefolds\\
and flip graphs of tetrahedralizations}
\author[Osamu Fujino]{Osamu Fujino}
\author[Hiroshi Sato]{Hiroshi Sato}
\address{Department of
Mathematics, Graduate School of Science,
Kyoto University, Kyoto 606-8502, Japan}
\email{fujino@math.kyoto-u.ac.jp}
\address{Department of Applied Mathematics,
Faculty of Science, Fukuoka University,
8-19-1, Nanakuma, Jonan-ku, Fukuoka 814-0180, Japan}
\email{hirosato@fukuoka-u.ac.jp}

\date{2026/12/21, version 0.20}
\begin{document}
\begin{abstract}
We prove the Fujino--Sato conjecture in dimension three.
In fact, any two complete $\Q$-factorial toric threefolds
that are torically isomorphic in codimension one are
connected by flips, flops, and anti-flips.
Even for smooth complete toric threefolds, the minimum
number of such transformations needed for projectivization
can be any positive integer.
In our examples, this minimum is attained by a sequence
of flops through smooth threefolds. We also give a toric interpretation of the connected
components of flip graphs of tetrahedralizations.
As a consequence, the conjecture in dimension four
would imply that the flip graph of every finite point
set in convex and general position in $\R^3$ is connected.
\end{abstract}

\maketitle

\section{Introduction}\label{sec:intro}
Every complete toric variety admits a projective $\Q$-factorial
toric model that is torically isomorphic to it in codimension one
\cite[Theorem~1.1]{FujinoSatoProjectivity}.
In \cite[Conjecture~1.4]{FujinoSatoProjectivity}, we conjectured
that if the original variety is $\Q$-factorial, then such a model
can be reached by a finite sequence of flips, flops, and anti-flips.
Using Oda's classification, we verified this conjecture for smooth
complete toric threefolds of Picard number at most five
\cite[Theorem~1.5]{FujinoSatoProjectivity}.
In this paper, we prove the conjecture in dimension three in full
generality and study the minimum number of transformations needed
for projectivization.

In \cite{FujinoSatoSevenfold}, we explicitly construct
a complete $\Q$-factorial toric sevenfold of Picard
number $318$ that admits no elementary contractions.
This gives a counterexample to the conjecture.
In \cite{FujinoSatoFivefold}, we show that the conjecture
fails even for \emph{smooth} complete toric varieties
in every dimension at least five.
Together with our result in dimension three, this leaves
dimension four as the only open case.

This paper is the first in a series of three papers,
followed by \cite{FujinoSatoSevenfold} and \cite{FujinoSatoFivefold},
in which we explore
the interplay between discrete geometry and toric
birational geometry through the Fujino--Sato conjecture.

We work over an algebraically closed field of arbitrary characteristic.
We refer to Section~\ref{sec:prelim} for the definitions of flips,
flops, and anti-flips, which we also call \emph{elementary small
transformations}, and for the statement of
the Fujino--Sato conjecture (see Conjecture~\ref{conj:FS}).

Our first result is obtained by carrying out the minimal model
program proposed in the introduction to
\cite{FujinoSatoProjectivity}.

\begin{theorem}\label{thm:projectivization}
Let $X$ be a complete $\Q$-factorial toric threefold and let $X'$
be a projective $\Q$-factorial toric threefold that is torically
isomorphic to $X$ in codimension one. Then $X$ can be transformed into
$X'$ by finitely many flips, flops, and anti-flips.
\end{theorem}

In particular, Conjecture~\ref{conj:FS} holds in dimension three.
For a related result on the convexification of star-shaped
polyhedra by edge flips, see \cite[Theorem~1]{GaoCTH13}.

\smallskip

We next ask how many elementary small transformations are needed
to reach a projective model. The following result shows that the
minimum number can be any prescribed positive integer, even for
smooth complete toric threefolds.

\begin{theorem}\label{thm:length}
For every integer $k\geq 1$, there exists a smooth complete toric
threefold $X_k$ with the following properties.
\begin{enumerate}[label=\textup{(\roman*)},leftmargin=*]
\item Every sequence of toric flips, flops, or anti-flips from $X_k$
to a projective $\Q$-factorial toric threefold has length at least $k$.
The intermediate threefolds need not be smooth.
\item There is a sequence of $k$ toric flops from $X_k$ to a smooth
projective toric threefold, with every intermediate threefold smooth.
\end{enumerate}
\end{theorem}

The projective endpoint in Theorem~\ref{thm:length} is not prescribed.
The construction uses a nonregular grid triangulation based on the
whirlpool example of Kaibel and Ziegler \cite[\S1]{KaibelZiegler03}.

For a finite set $R$ of rational rays in $\R^d$, let $F(R)$
be the graph of complete simplicial fans with ray set $R$, with
edges given by elementary small transformations inducing the
identity on the common torus.
By Corollary~\ref{cor:threefold}, $F(R)$ is connected
when $d=3$ and $F(R)$ is nonempty. By Theorem~\ref{thm:length},
the distance from a smooth fan to the set of projective fans can
nevertheless be arbitrarily large as $R$ varies.

Our third result relates $F(R)$ in dimension four to
tetrahedralizations in dimension three.
We write $\pi_0$ for the set of connected components of a graph.

\begin{theorem}\label{thm:fs4graph}
Let $P$ be a three-dimensional convex polytope with vertex set $A$.
Assume that no four points of $A$ are coplanar.
Let $G(A)$ be the \emph{flip graph}
whose vertices are the tetrahedralizations
of $P$ with vertex set $A$ and whose edges are given by
geometric flips.

Then there exists a set $R$ of $|A|+1$ rational rays in
$\R^4$ such that $G(A)$ can be realized as an induced subgraph
of $F(R)$ and the inclusion induces a bijection
\[
 \pi_0 G(A)\longrightarrow\pi_0 F(R).
\]
\end{theorem}

All projective simplicial fans with ray set $R$ lie in a
single connected component of $F(R)$ (Proposition~\ref{prop:projective-fans}).
We therefore obtain the following corollary.

\begin{corollary}\label{cor:fs4graph}
Assume that Conjecture~\ref{conj:FS} holds in dimension
four. Then $G(A)$ is connected for every three-dimensional convex
polytope with vertex set $A\subset\R^3$ and no four vertices coplanar.
\end{corollary}

Here $G(A)$ is connected precisely when any two
tetrahedralizations of $P$ with vertex set $A$ can be joined by
geometric $2\leftrightarrow 3$ flips.
This connectivity question was recorded as open by Santos
\cite[p.~946]{Santos06} and later by Wagner and Welzl
\cite[\S12.6]{WagnerWelzl22}.
For a recent result on the connectivity of the flip
graph of full tetrahedralizations of configurations
of at most eight points in general position in
$\mathbb R^3$, see \cite{Kho26}.

Section~\ref{sec:prelim} recalls the definitions of flips, flops,
and anti-flips and states the Fujino--Sato conjecture.
We prove Theorem~\ref{thm:projectivization} in
Section~\ref{sec:projectivization} and construct the examples
of Theorem~\ref{thm:length} in Section~\ref{sec:length}.
Section~\ref{sec:fs4graph} is devoted to the proofs of
Theorem~\ref{thm:fs4graph} and Corollary~\ref{cor:fs4graph}.
Appendix~\ref{sec:triangulations} collects the definitions and
basic facts about triangulations and geometric flips used in
Sections~\ref{sec:length} and~\ref{sec:fs4graph}.

\subsection*{AI disclosure}
The authors used ChatGPT (OpenAI) to help develop mathematical
arguments, identify relevant references, and draft and revise
the manuscript. They also used it to write code to check the
construction of the threefolds $X_k$ and the prescribed flops.

The authors take full responsibility for the correctness,
originality, and integrity of this work.

\subsection*{Acknowledgments}
The first author was partially supported by JSPS KAKENHI Grant Number JP23K20787. The second author was partially supported by JSPS KAKENHI Grant Number JP24K06679.

\section{Preliminaries}\label{sec:prelim}

Recall that a toric variety is $\Q$-factorial if and only if its fan
is simplicial.

\begin{definition}[{\cite[Definition~2.2]{FujinoSatoProjectivity}}]
\label{def:flip}
Let $\varphi\colon X\to W$ be a small projective toric birational
morphism from a $\Q$-factorial toric variety $X$ with $\rho(X/W)=1$.
For a $\Q$-Cartier $\Q$-divisor $D$ on $X$, we call $\varphi$
a \emph{$D$-flipping contraction} if $-D$ is $\varphi$-ample.

In this case there is a commutative diagram
\[
\begin{tikzcd}[column sep=2.5em,row sep=1.5em]
X \arrow[rr,dashed,"\phi"] \arrow[dr,"\varphi"']
  & & X^{+} \arrow[dl,"\varphi^{+}"] \\
  & W &
\end{tikzcd}
\]
with the following properties.
\begin{enumerate}[label=\textup{(\roman*)},leftmargin=*]
\item $\varphi^+\colon X^+\to W$ is a small projective toric
birational morphism.
\item $X^+$ is $\Q$-factorial.
\item $\rho(X^+/W)=1$.
\item The strict transform $D^+$ of $D$ on $X^+$ is
$\varphi^+$-ample.
\end{enumerate}
We call the induced birational map $\phi\colon X\dashrightarrow X^+$
the \emph{$D$-flip} of $\varphi$.
For any positive integer $r$ such that $rD$ is Cartier,
$\varphi^+$ is the natural projection
\[
 X^+=\operatorname{Proj}_{W}
 \bigoplus_{m\geq 0}\varphi_*\mathcal O_X(mrD)
 \longrightarrow W
\]
(see also \cite[Theorem~4.8]{FujinoSatoMori} for the case
where $D$ is torus invariant).

Since $\rho(X/W)=1$, there are three possibilities.
We call $\phi$ a \emph{flip} if $-K_X$ is $\varphi$-ample,
a \emph{flop} if $K_X$ is $\varphi$-numerically trivial, and
an \emph{anti-flip} if $K_X$ is $\varphi$-ample.
We refer to any of these maps as an
\emph{elementary small transformation}.
\end{definition}

Both $\varphi$ and $\varphi^+$ are small, so $\phi$ is an
isomorphism in codimension one. Thus the fans of $X$ and $X^+$
have the same set of rays once we identify their lattices via
the induced isomorphism of the dense tori.
If $X$ is complete, then $W$ is complete since $\varphi$ is surjective.
It follows that $X^+$ is complete since $\varphi^+$ is projective.

By \cite[Theorem~1.1]{FujinoSatoProjectivity}, every complete
toric variety has a projective $\Q$-factorial toric model that
is torically isomorphic to it in codimension one.
This led the authors to the following conjecture.

\begin{conjecture}[Fujino--Sato, {\cite[Conjecture~1.4]{FujinoSatoProjectivity}}]
\label{conj:FS}
Let $X$ be a complete $\Q$-factorial toric variety.
Then there exists a finite sequence of flips, flops, and anti-flips
\[
 X=X_0\dashrightarrow X_1\dashrightarrow\cdots
 \dashrightarrow X_m=X'
\]
such that $X'$ is a projective $\Q$-factorial toric variety.
\end{conjecture}

We now describe the conjecture in terms of the graph $F(R)$
introduced in Section~\ref{sec:intro}. Fix a lattice $N$ and a finite set $R$
of rational rays in $N_{\R}=N\otimes_{\Z}\R$.
Let $F(R)$ be the graph of complete simplicial fans with ray set
$R$ in the lattice $N$. Its edges are the elementary small
transformations of Definition~\ref{def:flip},
taken in either direction.
We identify the dense tori with the fixed torus of $N$
and require the transformations to induce the identity on it.
We denote by $F_{\mathrm{proj}}(R)$ the induced subgraph on the
vertices corresponding to projective toric varieties.

\begin{proposition}\label{prop:projective-fans}
Suppose that $F(R)$ is nonempty. Then $F_{\mathrm{proj}}(R)$ is
nonempty and connected. In particular, $F(R)$ is connected if and
only if Conjecture~\ref{conj:FS} holds for every toric variety
represented in $F(R)$.
\end{proposition}

\begin{proof}
By \cite[Theorem~1.1]{FujinoSatoProjectivity}, $F(R)$ has a
projective vertex. Let $X$ and $X'$ correspond to two projective
vertices. The identity on the common torus induces a birational
map $X\dashrightarrow X'$ which is an isomorphism in codimension one.

Let $D$ be the strict transform on $X$ of a very ample torus
invariant Cartier divisor on $X'$. Since $X$ is projective,
we can run the $D$-minimal model program
(see \cite[\S3]{FujinoSatoMori}).
After any sequence of $D$-flips, the transform $D_i$
of $D$ remains movable, since the birational map to $X'$ is an
isomorphism in codimension one. If $D_i$ is not nef, every curve
$C$ contracted at the next step satisfies $D_i\cdot C<0$ and
hence lies in the base locus of $|mD_i|$ for $m$ sufficiently
divisible. This locus has codimension at least two, so the
contraction is small. Thus the program consists entirely of
$D$-flips through projective $\Q$-factorial toric varieties.

The program terminates with a model $Y$ on which the
transform $D_Y$ is nef and hence semiample. Since small
modifications preserve the section ring, a sufficiently divisible
multiple of $D_Y$ defines a toric birational morphism $Y\to X'$
extending the identity on the common torus. The fan of $Y$ refines
the simplicial fan of $X'$ without introducing any new rays.
The two fans therefore coincide.
Thus the projective vertices of $F(R)$ form a
connected subgraph.
Hence $F(R)$ is connected if and only if each vertex
can be joined to a projective vertex.
This is equivalent to the stated condition, since
elementary small transformations preserve the rays under the
induced identifications of the dense tori.
\end{proof}

\section{Projectivization of toric threefolds}
\label{sec:projectivization}

\begin{proof}[Proof of Theorem~\ref{thm:projectivization}]
Identify the dense tori of $X$ and $X'$ via the given toric
isomorphism in codimension one.
Take a very ample torus invariant Cartier divisor $D'$ on $X'$
and let $D$ be its strict transform on $X$. Since $D'$ is free,
for every torus invariant prime divisor $P$ on $X$ there is an effective
torus invariant divisor $E\sim D$ whose support does not contain $P$.
This property is preserved under small modifications.

If $D$ is not nef, there exists a torus invariant curve
$C$ with $D\cdot C<0$ by
\cite[Theorem~6.3.12]{CLS11}. At least two torus invariant prime divisors have negative intersection
with $C$; otherwise, choosing $E$ to avoid the only such divisor
(if any) gives $D\cdot C=E\cdot C\geq0$.
They must contain $C$ and hence are precisely the two invariant prime
divisors $D_1$ and $D_2$ containing $C$.
Let $\langle v_1,v_2,v_3\rangle$ and
$\langle v_1,v_2,v_4\rangle$ be the two maximal cones adjacent to
the wall corresponding to $C$, where the $v_i$ are primitive ray
generators and $v_1,v_2$ correspond to $D_1,D_2$, respectively.
Since $D_1\cdot C<0$ and $D_2\cdot C<0$, their wall relation has the form
\[
a_3v_3+a_4v_4=b_1v_1+b_2v_2,
\qquad a_3,a_4,b_1,b_2>0
\]
(see \cite[Proposition~6.4.4]{CLS11}).
The union of these two maximal cones is therefore a strongly
convex cone with a quadrilateral section.
Merging the two cones and deleting their common wall gives a
complete fan, since the boundary is unchanged.
The associated proper toric birational morphism
$\varphi\colon X\to W$ is an isomorphism away from $C$ and
contracts $C$ to a point.
Hence $\varphi$ is small, $\rho(X/W)=1$, and $-D$ is
$\varphi$-ample by the fiberwise ampleness criterion.
Thus $\varphi$ is a $D$-flipping contraction in the
sense of Definition~\ref{def:flip}.

We can therefore run the $D$-minimal model program, consisting only
of $D$-flips. By \cite[Theorems~4.8 and~4.9]{FujinoSatoMori},
all intermediate models are complete and $\Q$-factorial, and the
program terminates at a model $Y$ on which the strict transform $D_Y$
of $D$ is nef. Each step is a flip, flop, or anti-flip according to
the sign of the canonical divisor on the contracted curve.

Finally, $D_Y$ is semiample. Since small modifications preserve
the section ring, a sufficiently divisible multiple of $D_Y$
defines a toric birational morphism $Y\to X'$ extending the
identity on the common torus. As in the proof of
Proposition~\ref{prop:projective-fans}, the two fans coincide.
\end{proof}

\begin{corollary}\label{cor:threefold}
Any two complete $\Q$-factorial toric threefolds that are torically
isomorphic in codimension one are connected by finitely many
flips, flops, and anti-flips.
\end{corollary}

\begin{proof}
Apply Theorem~\ref{thm:projectivization} to a common projective model.
\end{proof}

\section{Examples with prescribed projectivization length}
\label{sec:length}

\subsection{Triangulations and fans}\label{subsec:triangulations-fans}

We use the convex convention for support functions.
Thus, if $h$ is strictly convex on a complete simplicial fan
and $\ell_\sigma$ is its linear piece on a maximal cone $\sigma$,
then $h(v)>\ell_\sigma(v)$ for every primitive ray generator
$v$ outside $\sigma$.

We will construct three-dimensional fans from triangulations
of convex lattice polygons in $\R^2$.
Let $P\subset\R^2$ be such a polygon and let $\mathcal T$ be
a triangulation of $P$ with vertices in $\Z^2$.
For $u\in\Z^2$, put
\[
  \widehat u=(u,1)\in\Z^3.
\]
For each triangle of $\mathcal T$, take the cone generated by
its three lifted vertices.
These cones and their faces form a simplicial fan with support
$\cone(P\times\{1\})\subset\R^3$.
We will complete this fan in Section~\ref{subsec:completion}.

The triangulation $\mathcal T$ is called \emph{regular} if
there exists a continuous convex function $f\colon P\to\R$
which is affine on each triangle and bends strictly across
every interior edge
(see Definition~\ref{def:regular} in
Appendix~\ref{sec:triangulations}).
The corresponding piecewise linear function $h$ on the
associated fan is determined by
\[
  h(\widehat u)=f(u)
\]
for every vertex $u$ of $\mathcal T$.
Convexity of $f$ is equivalent to convexity of $h$, and strict
bending across an interior edge of $\mathcal T$ corresponds
to strict bending across the associated two-dimensional cone.

\subsection{The grid triangulation}
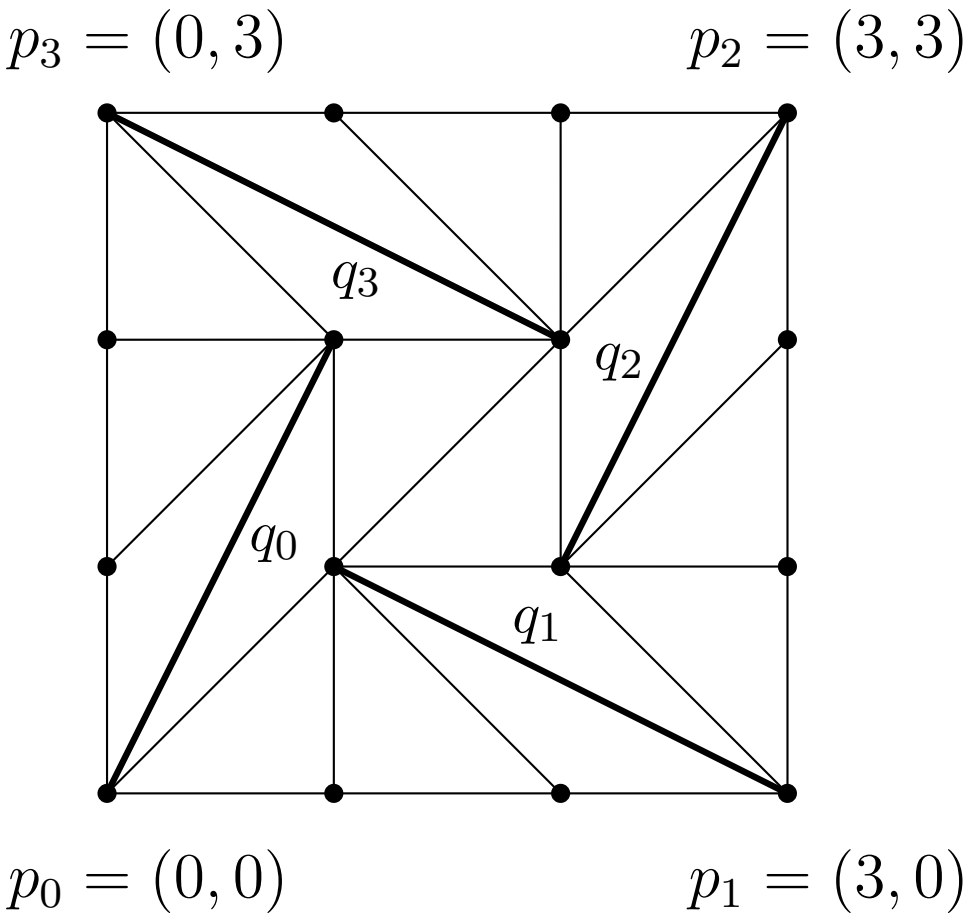
\begin{figure}[htbp]
\centering
\begin{tikzpicture}[scale=1.5, line cap=round, line join=round]

  \coordinate (p0) at (0,0);
  \coordinate (p1) at (3,0);
  \coordinate (p2) at (3,3);
  \coordinate (p3) at (0,3);

  \coordinate (q0) at (1,1);
  \coordinate (q1) at (2,1);
  \coordinate (q2) at (2,2);
  \coordinate (q3) at (1,2);

  \draw (p0)--(p1)--(p2)--(p3)--cycle;
  \draw (q0)--(q1)--(q2)--(q3)--cycle;

  \draw (q0)--(p0) (q0)--(1,0) (q0)--(2,0);
  \draw (q1)--(p1) (q1)--(3,1) (q1)--(3,2);
  \draw (q2)--(p2) (q2)--(2,3) (q2)--(1,3);
  \draw (q3)--(p3) (q3)--(0,2) (q3)--(0,1);

  \draw (q0)--(q2);

  \draw[very thick] (p1)--(q0) (p2)--(q1)
                    (p3)--(q2) (p0)--(q3);

  \foreach \x in {0,1,2,3}
    \foreach \y in {0,1,2,3}
      \fill (\x,\y) circle (1.2pt);

  \foreach \i/\xx/\yy/\dy in
    {0/0/0/-13pt,1/3/0/-13pt,2/3/3/7pt,3/0/3/7pt}{
      \node[anchor=base,inner sep=0pt] (eq\i)
        at ([yshift=\dy]p\i) {$=$};
      \node[anchor=base east,inner sep=0pt]
        at ([xshift=-2pt]eq\i.base west) {$p_\i$};
      \node[anchor=base west,inner sep=0pt]
        at ([xshift=2pt]eq\i.base east) {$(\xx,\yy)$};
  }

  \node[font=\small,inner sep=0pt] at (0.74,1.10) {$q_0$};
  \node[font=\small,inner sep=0pt] at (1.90,0.74) {$q_1$};
  \node[font=\small,inner sep=0pt] at (2.26,1.90) {$q_2$};
  \node[font=\small,inner sep=0pt] at (1.10,2.26) {$q_3$};

\end{tikzpicture}
\caption{The original triangulation of $[0,3]^2$.
The four marked edges are drawn in bold.}
\label{fig:original}
\end{figure}

Following the whirlpool triangulation in
\cite[\S1]{KaibelZiegler03}, we consider the following
triangulation of the square $[0,3]^2\subset\R^2$.
Let $p_0=(0,0)$, $p_1=(3,0)$, $p_2=(3,3)$, and $p_3=(0,3)$ be
the outer corners. Let $q_0=(1,1)$, $q_1=(2,1)$, $q_2=(2,2)$,
and $q_3=(1,2)$ be the inner corners. Indices are taken modulo four.
In the trapezoid $p_ip_{i+1}q_{i+1}q_i$ choose the diagonal
$p_{i+1}q_i$. Join $q_i$ to the three unit segments along the
outer side $[p_i,p_{i+1}]$. Triangulate the inner square by $q_0q_2$.
This gives a triangulation of $[0,3]^2$ using all its lattice points.
We mark the four edges $p_{i+1}q_i$. See Figure~\ref{fig:original}.

\begin{lemma}\label{nonprojective}
Any complete simplicial fan in $\R^3$ containing the four
marked two-dimensional cones
$\langle\widehat p_{i+1},\widehat q_i\rangle$
$(i=0,1,2,3)$ is nonprojective.
\end{lemma}

\begin{proof}
The ray relations
\begin{equation}\label{eq:cycle}
\widehat p_{i+1}+3\widehat q_i
=\widehat p_i+3\widehat q_{i+1}
\end{equation}
follow from $p_{i+1}-p_i=3(q_{i+1}-q_i)$.
Suppose that such a fan is projective and let $h$ be a
strictly convex support function on it.
For each $i$, choose a maximal cone $\tau_i$ containing
$\langle\widehat p_{i+1},\widehat q_i\rangle$
and let $\ell_i$ be the linear piece of $h$ on $\tau_i$.
Since $\tau_i$ is simplicial, at least one of
$\widehat p_i$ and $\widehat q_{i+1}$ lies outside $\tau_i$.
Thus, by \eqref{eq:cycle} and the strict convexity of $h$,
we have
\[
\begin{aligned}
h(\widehat p_{i+1})+3h(\widehat q_i)
&=\ell_i(\widehat p_{i+1})+3\ell_i(\widehat q_i)\\
&=\ell_i(\widehat p_i)+3\ell_i(\widehat q_{i+1})\\
&<h(\widehat p_i)+3h(\widehat q_{i+1}).
\end{aligned}
\]
Putting $d_i=3h(\widehat q_i)-h(\widehat p_i)$, we obtain
\[
d_0<d_1<d_2<d_3<d_0,
\]
a contradiction.
\end{proof}

\begin{lemma}\label{lem:exchange}
Let $\Sigma$ be the fan in
$\mathbb{R}^3$ associated to the above triangulation
and put $\sigma=\operatorname{Cone}([0,3]^2\times\{1\})$.
By a single diagonal exchange, we obtain a fan $\Sigma^+$
from $\Sigma$ such that the toric morphism
$X_{\Sigma^+}\to U_\sigma$ is projective.
Both $X_\Sigma$ and $X_{\Sigma^+}$ are smooth.
\end{lemma}

\begin{proof}
Replace the edge from $p_1=(3,0)$ to $q_0=(1,1)$
by the edge from $(2,0)$
to $q_1=(2,1)$.
\begin{figure}[htbp]
\centering
\begin{tikzpicture}[scale=1.1, line cap=round, line join=round]

  \foreach \s in {0,5}{
    \begin{scope}[shift={(\s,0)}]

      \draw (0,0) rectangle (3,3);
      \draw (1,1) rectangle (2,2);

      \draw (1,1)--(0,0) (1,1)--(1,0) (1,1)--(2,0);
      \draw (2,1)--(3,0) (2,1)--(3,1) (2,1)--(3,2);
      \draw (2,2)--(3,3) (2,2)--(2,3) (2,2)--(1,3);
      \draw (1,2)--(0,3) (1,2)--(0,2) (1,2)--(0,1);

      \draw (3,3)--(2,1) (0,3)--(2,2) (0,0)--(1,2);

      \draw (1,1)--(2,2);

      \ifnum\s=0\relax
        \draw[very thick] (3,0)--(1,1);
        \node[below] at (1.5,-0.15) {Original};
      \else
        \draw[very thick] (2,0)--(2,1);
        \node[below] at (1.5,-0.15) {After the exchange};
      \fi

      \foreach \x in {0,1,2,3}
        \foreach \y in {0,1,2,3}
          \fill (\x,\y) circle (1.1pt);

    \end{scope}
  }

  \draw[->,dashed,thick] (3.35,1.5)--(4.65,1.5);

\end{tikzpicture}
\caption{The diagonal exchange in the grid triangulation.}
\label{fig:after-exchange}
\end{figure}
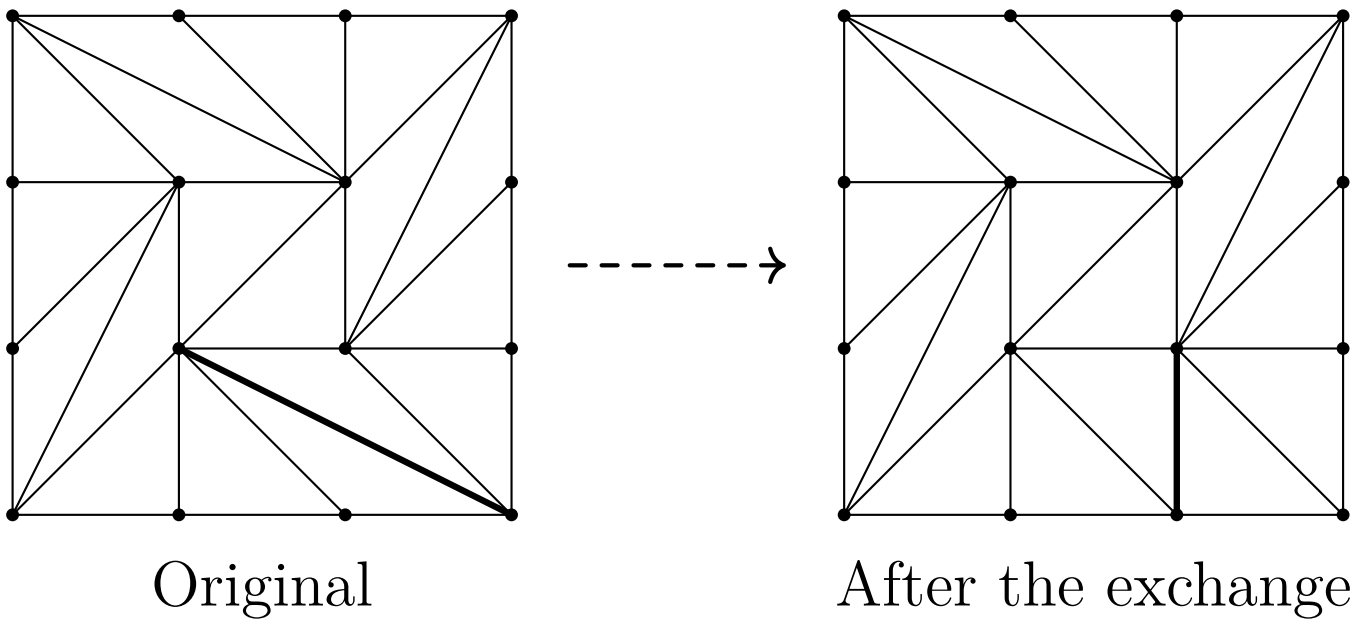
The two triangles involved form a parallelogram.
Since both triangulations use all the lattice points
of the square, they are unimodular.
Hence both $\Sigma$ and $\Sigma^+$ are smooth.
Moreover, the resulting triangulation is regular
(see \cite[\S1]{KaibelZiegler03}).
Hence the toric morphism $X_{\Sigma^+}\to U_\sigma$
is projective.
For later use, we give an explicit lifting function $f$ by assigning
the heights shown in Figure~\ref{fig:heights}(a).
For an interior edge shared by two triangles, let $T$ be one of them
and let $v$ be the vertex of the other triangle opposite the edge.
We consider the difference between $f(v)$ and the value at $v$ of the
affine extension of $f|_T$.
This difference is independent of the choice of $T$, since the triangulation is unimodular.
The values are shown in Figure~\ref{fig:heights}(b).

\begin{figure}[htbp]
\centering
\begin{tikzpicture}[scale=1.8,line cap=round,line join=round,
                    every node/.style={font=\small}]
  \newcommand{\drawregulargrid}{\draw (0,0) rectangle (3,3);
    \draw (1,1) rectangle (2,2);
    \draw (1,1)--(0,0) (1,1)--(1,0) (1,1)--(2,0);
    \draw (2,1)--(3,0) (2,1)--(3,1) (2,1)--(3,2);
    \draw (2,2)--(3,3) (2,2)--(2,3) (2,2)--(1,3);
    \draw (1,2)--(0,3) (1,2)--(0,2) (1,2)--(0,1);
    \draw (3,3)--(2,1) (0,3)--(2,2) (0,0)--(1,2);
    \draw (1,1)--(2,2) (2,0)--(2,1);
  }

  \begin{scope}
    \drawregulargrid
    \foreach \x/\y/\h in {
      0/0/6,1/0/-2,2/0/-8,3/0/20,
      0/1/6,1/1/-13,2/1/-18,3/1/12,
      0/2/8,1/2/-14,2/2/-21,3/2/5,
      0/3/11,1/3/6,2/3/2,3/3/0}
      \node[fill=white,inner sep=1.5pt] at (\x,\y) {$\h$};
    \node[font=\normalsize] at (1.5,-0.43) {(a) Heights at the vertices};
  \end{scope}

  \begin{scope}[shift={(4.3,0)}]
    \drawregulargrid
    \foreach \x in {0,1,2,3}
      \foreach \y in {0,1,2,3}
        \fill (\x,\y) circle (1.1pt);
    \foreach \xa/\ya/\xb/\yb/\d in {
      0/0/1/1/10,0/0/1/2/1,1/0/1/1/2,
      2/0/1/1/1,2/0/2/1/33,3/0/2/1/2,
      0/1/1/2/2,1/1/2/1/7,1/1/1/2/11,
      1/1/2/2/2,2/1/3/1/1,2/1/2/2/29,
      2/1/3/2/2,2/1/3/3/2,0/2/1/2/1,
      1/2/2/2/19,1/2/0/3/15,2/2/0/3/2,
      2/2/1/3/1,2/2/2/3/2,2/2/3/3/26}
      \node[fill=white,inner sep=1.2pt]
        at ({(\xa+\xb)/2},{(\ya+\yb)/2}) {$\d$};
    \node[font=\normalsize] at (1.5,-0.43) {(b) Differences across interior edges};
  \end{scope}
\end{tikzpicture}
\caption{The lifting function and the differences across interior edges
for the triangulation after the diagonal exchange.}
\label{fig:heights}
\end{figure}
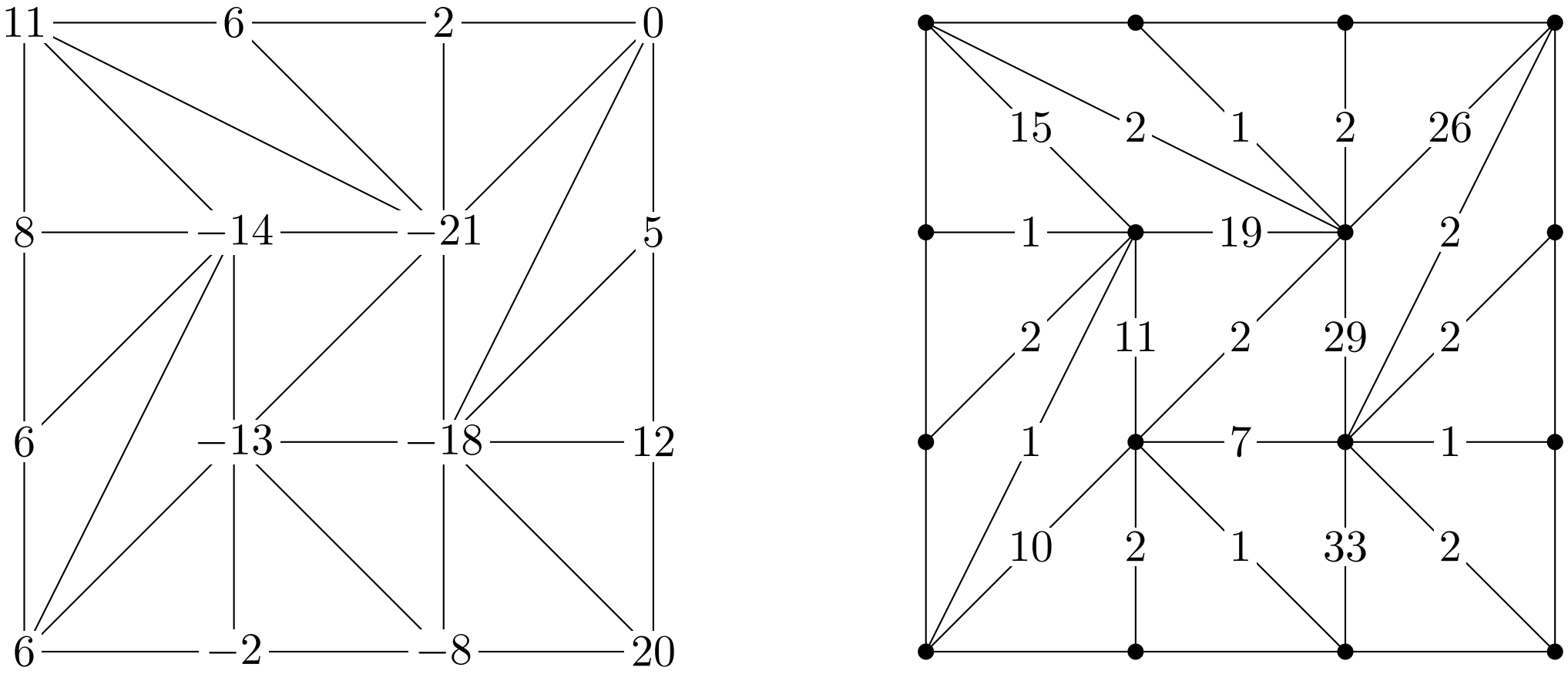

For example, let $T$ be the triangle with vertices $(2,0)$, $p_1$,
and $q_1$.
The affine extension of $f|_T$ takes the value $-46$ at $q_0$,
whereas $f(q_0)=-13$.
The corresponding difference is therefore $33$.
All the differences in Figure~\ref{fig:heights}(b) are positive,
so $f$ is convex on the square and bends strictly across every
interior edge.
Moreover, the restriction of $f$ to each side of the square
bends strictly at the two intermediate lattice points, as is clear
from Figure~\ref{fig:heights}(a).
\end{proof}

\subsection{Gluing and completion}\label{subsec:completion}
\begin{figure}[htbp]
\centering
\begin{tikzpicture}[scale=0.92, line cap=round, line join=round]

\newcommand{\draworiginal}[2]{\begin{scope}[shift={(#1,#2)}]
    \draw[thick] (0,0) rectangle (3,3);

    \draw (1,1)--(2,1)--(2,2)--(1,2)--cycle;

    \draw (1,1)--(0,0) (1,1)--(1,0) (1,1)--(2,0);
    \draw (2,1)--(3,0) (2,1)--(3,1) (2,1)--(3,2);
    \draw (2,2)--(3,3) (2,2)--(2,3) (2,2)--(1,3);
    \draw (1,2)--(0,3) (1,2)--(0,2) (1,2)--(0,1);

    \draw (1,1)--(2,2);

    \draw[very thick] (3,0)--(1,1);
    \draw[very thick] (3,3)--(2,1);
    \draw[very thick] (0,3)--(2,2);
    \draw[very thick] (0,0)--(1,2);

    \foreach \x in {0,1,2,3}
      \foreach \y in {0,1,2,3}
        \fill (\x,\y) circle (1.0pt);
  \end{scope}
}

\newcommand{\drawreflected}[2]{\begin{scope}[shift={(#1,#2)}]
    \draw[thick] (0,0) rectangle (3,3);

    \draw (1,1)--(2,1)--(2,2)--(1,2)--cycle;

    \draw (2,1)--(3,0) (2,1)--(2,0) (2,1)--(1,0);
    \draw (1,1)--(0,0) (1,1)--(0,1) (1,1)--(0,2);
    \draw (1,2)--(0,3) (1,2)--(1,3) (1,2)--(2,3);
    \draw (2,2)--(3,3) (2,2)--(3,2) (2,2)--(3,1);

    \draw (2,1)--(1,2);

    \draw[very thick] (0,0)--(2,1);
    \draw[very thick] (0,3)--(1,1);
    \draw[very thick] (3,3)--(1,2);
    \draw[very thick] (3,0)--(2,2);

    \foreach \x in {0,1,2,3}
      \foreach \y in {0,1,2,3}
        \fill (\x,\y) circle (1.0pt);
  \end{scope}
}

\draworiginal{0}{0}
\drawreflected{3}{0}
\draworiginal{6}{0}

\node at (10.0,1.5) {$\cdots$};

\end{tikzpicture}
\caption{The triangulation of $[0,3k]\times[0,3]$ is obtained by
placing the original grid triangulation in the first square and
reflecting successively across the common sides.}
\label{fig:strip}
\end{figure}
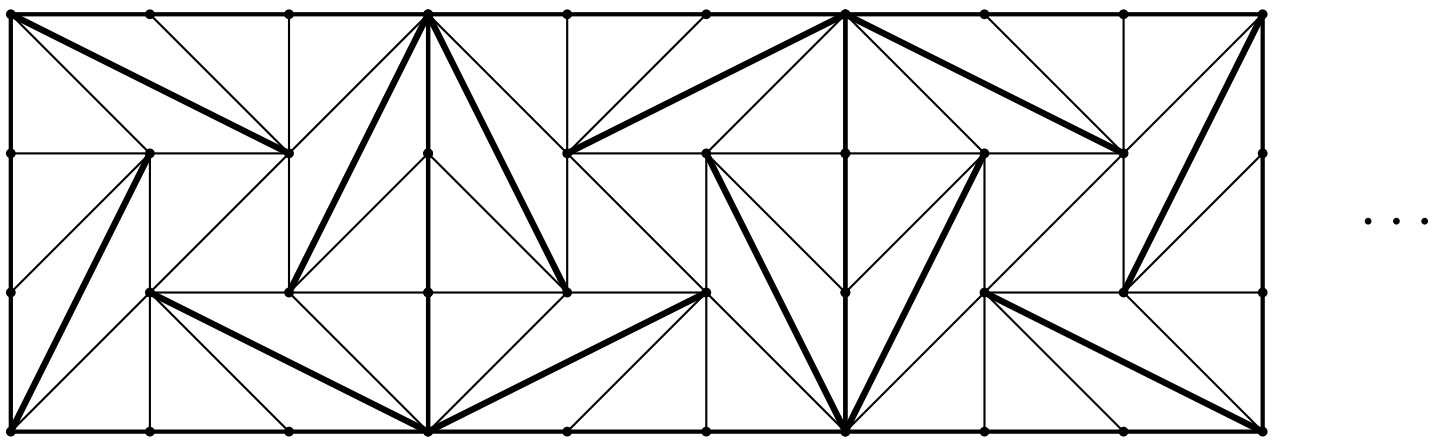

Divide $P=[0,3k]\times[0,3]$ into $k$ squares of side length three,
numbered from left to right.
Use the original triangulation in the first square.
For $i=1,\ldots,k-1$, reflect the triangulation of the $i$-th square
across the line $x=3i$ to obtain the triangulation of
the $(i+1)$-st square.
See Figure~\ref{fig:strip}.
The boundary subdivisions agree.
After performing the indicated diagonal exchange in each
square, we extend the function $f$ constructed in the
proof of Lemma~\ref{lem:exchange} to $P$ by successive reflections
across the lines $x=3i$ $(i=1,\ldots,k-1)$.
The resulting piecewise affine function is continuous on $P$.
Put
\[
g(x,y)=\sum_{j=1}^{k-1}\max\{0,x-3j\}.
\]
The function $g$ is affine on each square and bends
strictly across each seam.
For a sufficiently large positive integer $M$, the function
$f+Mg$ bends strictly across every interior edge,
including those along the seams.
Hence the resulting triangulation of $P$ is regular.
The restriction of $f+Mg$ to each of the four sides of $P$
bends strictly at every intermediate lattice point:
away from the seams this follows from the construction of $f$,
and at the endpoints of the seams it follows from the added bend.

Lift the grid points to height one in $\Z^3$ and take the cones
over the triangles.
Put $a=(-1,-1,-1)$.
For every choice of the indicated diagonals, complete the
associated fan by adjoining
$\langle a,\widehat u,\widehat v\rangle$ for each boundary segment $[u,v]$
between consecutive lattice points of $P$.
These cones and the upper cones form a complete fan, since they
are obtained by coning the subdivided boundary of the pyramid
$\conv(P\times\{1\},a)$ from its interior point $0$.
The construction gives the same side cones for every choice of
the indicated diagonals.

Let $\Delta$ be the fan consisting of the cones over
the proper faces of the pyramid $\conv(P\times\{1\},a)$.
Since the origin lies in the interior of the pyramid,
$X_\Delta$ is projective.
The complete fan obtained above from the regular triangulation
of $P$ after all $k$ diagonal exchanges is a refinement
of $\Delta$.
Let $h$ be the support function on this refinement defined by
\[
h(\widehat u)=(f+Mg)(u),\qquad h(a)=0.
\]
By the regularity of the triangulation and the strict
convexity along the boundary of $P$, the function $h$
is relatively strictly convex over $\Delta$.
Since the refined fan is simplicial and $h$ takes integral
values on the primitive ray generators, some positive integer
multiple of $h$ is integral on each cone.
Hence the induced toric morphism to $X_\Delta$ is projective
(see \cite[Theorem~7.2.12]{CLS11}).
Therefore the completion is projective.

The upper cones are smooth for every choice of the indicated
diagonals, by unimodularity. Resolve the projective completion
by a sequence of projective star subdivisions that leaves every
smooth cone unchanged \cite[Theorem~11.1.9]{CLS11}. The subdivisions
affect only the common side fan and can be performed identically
on the other completions.
Thus, after these common subdivisions, the complete fan
corresponding to any choice of the indicated diagonals
in the $k$ squares is smooth.
The fan obtained after all $k$ diagonal exchanges
remains projective.
The extra rays introduced in the side fan are
already present in the starting fan and are kept throughout.

\begin{proof}[Proof of Theorem~\ref{thm:length}]
Let $X_k$ be the smooth complete toric threefold
constructed above before any diagonal exchange.
As in the proof of Theorem~\ref{thm:projectivization},
merging the two cones
over each parallelogram gives a small projective
contraction of relative Picard number one.
Since the four primitive ray generators involved lie
in the height-one hyperplane, the contraction is
$K$-trivial.
Thus each of the $k$ prescribed diagonal exchanges
is an elementary flop.
By construction, all intermediate threefolds are smooth,
and the final threefold is projective.

For the lower bound, the $k$ sets of four marked
two-dimensional cones are disjoint.
By Lemma~\ref{nonprojective}, applied to each of the $k$ squares,
every projective endpoint must omit at least one
marked cone from each set.
Recall that an elementary small transformation of
a complete $\Q$-factorial toric threefold deletes
exactly one two-dimensional cone
(see, for example, \cite[3.6 and 3.7]{Sato05}).
Therefore the length of any such sequence is at~least~$k$.
\end{proof}
\begin{remark}[Independent computational verification]
For any given positive integer $k$, the code in
\cite{FujinoSatoThreefoldCode} constructs the fan of $X_k$,
checks the prescribed sequence of $k$ flops, and verifies
the projectivity of the final threefold using exact integer
arithmetic.
We also checked the grid triangulation and its four marked
edges in Figure~\ref{fig:original}, the diagonal exchange in
Figure~\ref{fig:after-exchange}, and the successive reflections
in Figure~\ref{fig:strip}.
Using the heights in Figure~\ref{fig:heights}(a), we recomputed
the differences across all $21$ interior edges and confirmed
the positive values shown in Figure~\ref{fig:heights}(b).
These computations are not used in the proof.
\end{remark}

\section{Toric fourfolds and flip graphs of tetrahedralizations}
\label{sec:fs4graph}

\subsection{Tetrahedralizations and complete fans}
\label{subsec:tetrafans}
Let $P$, $A$, and $G(A)$ be as in Theorem~\ref{thm:fs4graph}.
The edges of $G(A)$ are given by geometric flips
(see Definition~\ref{def:geomflip} in Appendix~\ref{sec:triangulations}).
Since every point of $A$ is a vertex of $P$,
every tetrahedralization of $P$ with vertices in $A$
is \emph{full} (see Definition~\ref{def:triangulation}).
Thus the two flip graphs considered in
\cite{FujinoSatoFivefold} coincide in our setting.

We first explain why only $2\leftrightarrow 3$ flips
need to be considered.
Recall that a geometric flip is supported on a circuit,
that is, a minimally affinely dependent subset of $A$.
Since any four points of $A$ are affinely independent
and any five points are affinely dependent,
every circuit consists of exactly five points.
Moreover, since every point of $A$ is a vertex of $P$,
none of these five points lies in the convex hull of the others.
This rules out $1\leftrightarrow 4$ flips.
Thus, in the unique affine dependence up to scaling,
two coefficients have one sign and three have the other.
Consequently, the convex hull of the circuit is a triangular
bipyramid, and the corresponding geometric flip replaces
two tetrahedra sharing a triangle by three tetrahedra
sharing an edge, or conversely.

We next reduce Theorem~\ref{thm:fs4graph} to the rational case.
Since any four points of $A$ are affinely independent,
we can approximate the points of $A$ by rational points
without changing the signs of any of the affine
four-point determinants.
Let $A'\subset\Q^3$ be the resulting point configuration.
Then $A$ and $A'$ have the same oriented matroid.
In particular, $A'$ is again in convex and general position.
By \cite[Corollary~4.1.44]{DRS10}, we have
$G(A)\simeq G(A')$.

Since $|A'|=|A|$, it suffices to prove the theorem
for $A'$ and compose the resulting embedding with this isomorphism.
We may therefore assume that $A\subset\Q^3$.

Take a rational point
in the interior of $P$
which
does not lie on any plane spanned by three vertices
of $P$,
and make it the origin $0$ of $\R^3$.

Put
\[
 r_a=(a,1)\quad(a\in A),\qquad p=(0,-1)\in\R^3\times\R.
\]
Let $R$ be the set of rays generated by these vectors.
Thus $R$ consists of $|A|+1$ rational rays in $\R^4$.
Note that the vectors $r_a$ need not be primitive
lattice vectors.

For a tetrahedralization $T$, let $\widehat T$ consist of the
cones over the tetrahedra of $T$ at height one, the cones
generated by $p,r_a,r_b,r_c$ for the facets $\conv(a,b,c)$ of
$P$, and all their faces.
The origin lies in the interior of the pyramid
\[
 Q=\conv(P\times\{1\},p).
\]
Since every facet of $P$ is a triangle, the
tetrahedralization $T$ of the base induces a
triangulation of the boundary of $Q$.
Taking the cones over the simplices of this
triangulation, we obtain the complete simplicial
fan $\widehat T$.
Writing $t$ for the last coordinate, we recover $T$
by intersecting the maximal cones of $\widehat T$ that do not
contain $p$ with the hyperplane $t=1$.
Thus $T\mapsto\widehat T$ is injective.

\subsection{Proof of Theorem~\ref{thm:fs4graph}}
We show that $T\mapsto\widehat T$ identifies $G(A)$
with an induced subgraph of $F(R)$ and induces a bijection on
connected components.
The point is that a path in $F(R)$ between
$\widehat T$ and $\widehat T'$ may change the cones
containing $p$.
We will show that such a path can be replaced by
another path with the same endpoints which leaves
all the cones containing $p$ unchanged.

\smallskip
\noindent\textit{Step 1. Elementary small transformations.}
We describe the edges of $F(R)$ in terms of wall relations.
By our assumptions on $A$ and the choice of the origin,
any four vectors in
$\{r_a\mid a\in A\}\cup\{p\}\subset\R^4$
are linearly independent.

Up to interchanging the two sides, the wall relation of a small
contraction associated with an edge of $F(R)$ has the form
\[
 a_1x_1+a_2x_2=b_1y_1+b_2y_2
 \quad\text{or}\quad
 a_1x_1+a_2x_2=b_1y_1+b_2y_2+b_3y_3,
\]
where the $x_i$ and $y_j$ are primitive ray generators and all
coefficients are positive (see \cite[3.6 and 3.7]{Sato05}).
The first possibility is excluded by linear independence.
In the second case, the image of the exceptional locus has
dimension $4-2-3+1=0$. The only change in the set
of maximal cones is therefore
\[
 \{\langle x_i,y_1,y_2,y_3\rangle\mid i=1,2\}
 \longleftrightarrow
 \{\langle x_1,x_2,y_j,y_k\rangle\mid 1\le j<k\le 3\}.
\]
Note that the above exchange is always possible whenever
the two maximal cones on the left occur with the indicated
wall relation.
Indeed, since all three generators of their common wall
appear on the right-hand side of the wall relation,
their union is a strongly convex cone with simplicial boundary.
Thus merging them gives a small projective contraction of
relative Picard number one, as in the proof of
Theorem~\ref{thm:projectivization}.

We call such an exchange in either direction a \emph{move}.
A move is \emph{ordinary} if none of the five rays is generated
by $p$. The ordinary moves on $\widehat T$ correspond precisely
to the geometric flips of $T$, as is seen by taking the
section $t=1$.
All fans of the form $\widehat T$ have the same cones
containing $p$, whereas every move involving $p$ changes at least
one such cone. Hence $T\mapsto\widehat T$ identifies $G(A)$ with
an induced subgraph of $F(R)$.

\smallskip
\noindent\textit{Step 2. Flips with respect to $D_p$.}
Let $K=\cone(P\times\{1\})$. For a vertex $\Sigma$ of $F(R)$, put
\[
 K_\Sigma:=\bigcup_{\substack{\sigma\in\Sigma\\p\notin\sigma}}\sigma
 \ \subseteq\ K.
\]
Our aim is to enlarge $K_\Sigma$ until it coincides with $K$.
We write $pabc$ for $\langle p,r_a,r_b,r_c\rangle$ and use
similar notation for other cones.

Let $D_p$ and $D_a$ denote the invariant prime divisors on
$X_\Sigma$ corresponding to $p$ and $r_a$, respectively.
As in the proof of Theorem~\ref{thm:projectivization},
we show that if $D_p\cdot C<0$ for an invariant curve $C$, then
all three invariant prime divisors containing $C$ have negative
intersection with $C$.
For each $a\in A$, choose a rational linear form $\ell_a$ with
$\ell_a(a)=1>\ell_a(b)$ for every $b\ne a$.
The linear form $t-\ell_a(x)$ gives
\[
 D_p\sim_{\Q}\sum_{b\ne a} q_{ab}D_b,\qquad q_{ab}>0.
\]
Indeed, it takes the value $-1$ at $p$, vanishes on $r_a$,
and is positive on every other ray.

Let $C$ be an invariant curve with $D_p\cdot C<0$.
Then $C\subset D_p$, so we may write $C=V(pab)$.
Using the above equivalence first for $a$ and then for $b$,
we obtain $D_b\cdot C<0$ and $D_a\cdot C<0$, since
$D_i\cdot C\geq 0$ for every $i\in A\setminus\{a,b\}$.
Thus, if $pabc$ and $pabd$ are the two maximal cones containing
$pab$, the wall relation has the form
\[
 \lambda r_c+\mu r_d=\alpha r_a+\beta r_b+\delta p,
 \qquad \lambda,\mu,\alpha,\beta,\delta>0
\]
(see \cite[Proposition~6.4.4]{CLS11}).
Here and below we use the given ray generators, rescaling
the coefficients accordingly. By Step~1 the $D_p$-flip at $C$ is
\[
 \{pabc,pabd\}\longrightarrow\{pacd,pbcd,abcd\}.
\]
We call this a \emph{filling} at $pab$, since it adds the tetrahedron
$\conv(a,b,c,d)$ to the section of $K_\Sigma$ at $t=1$.
In any move involving $p$, the ray of $p$ must occur on the
three-term side of the wall relation.
Indeed, if the two-term side involved $p$ and $r_a$,
applying the linear form $t-\ell_a(x)$ would give a negative
value on that side and a positive value on the other.
Thus every move involving $p$ is a filling in one direction.

Each filling adds one maximal cone avoiding $p$ and removes
none of them. Thus $K_\Sigma$ strictly increases and the process
terminates. At termination $D_p$ is nef, since it is nonnegative
on every invariant curve. Thus, with our sign convention, the
piecewise linear function $h$ on $\Sigma$ with $h(p)=1$ and
$h(r_a)=0$ for all $a\in A$ is convex
(see \cite[Theorems~6.1.7 and~6.3.12]{CLS11}).
On each cone, $h$ is nonnegative and vanishes precisely on the
face generated by the rays other than the ray of $p$. Thus
\[
 K_\Sigma=h^{-1}(0)
\]
is a convex cone. Since it contains every $r_a$, it must equal $K$.

Intersecting the maximal cones of $\Sigma$ that do not contain
$p$ with the hyperplane $t=1$ now gives a tetrahedralization
$T$ of $P$.
Every maximal cone containing $p$ meets $K$ in the facet
opposite $p$. This facet lies in $\partial K$, since $h$ is positive
on the rest of the cone. As the facets of $K$ are simplicial
and contain no other rays of $R$, completeness forces the cones
containing $p$ to be exactly those of $\widehat T$.
Hence $\Sigma=\widehat T$. Conversely, no filling is possible on
$\widehat T$ since $K_{\widehat T}=K$.
Thus every connected component of $F(R)$ contains a fan
of the form $\widehat T$. Together with Step~1, this shows
that the map
$\pi_0 G(A)\longrightarrow\pi_0 F(R)$
is well defined and surjective.
We prove its injectivity in Steps~3 and~4.

\smallskip
\noindent\textit{Step 3. Two possible first fillings.}
We show that after either first filling we can continue by
fillings to obtain fans that agree or differ by one ordinary move.
If the two curves to be contracted are disjoint, the
fillings commute. Otherwise, they meet at a torus fixed
point, so we may write the corresponding pairs of maximal
cones as $\{pabc,pabd\}$ and $\{pabc,pbce\}$.
Normalize the two wall relations so that the coefficient of
$r_b$ is $-1$ in both, and denote them by $w$ and $w'$.
\[
\begin{aligned}
 w  &\colon\ \lambda r_c+\mu r_d-\alpha r_a-r_b-s p=0,\\
 w' &\colon\ \lambda' r_a+\mu' r_e-\alpha' r_c-r_b-s' p=0.
\end{aligned}
\]
All the parameters are positive. We have $d\ne e$, since otherwise
these would be two linearly independent relations on the same five
rays. Also $s\ne s'$, since otherwise $w-w'$ would contradict the
linear independence of $r_a,r_c,r_d,r_e$. By symmetry, assume $s>s'$.

After filling at $pab$, the two maximal cones containing $pbc$
are $pbcd$ and $pbce$. Their wall relation is obtained by
eliminating $r_a$ in $\lambda'w+\alpha w'$. The coefficients
of $r_d,r_e$ are positive and that of $p$ is negative.
Thus we can fill at $pbc$ by Step~2. Similarly, eliminating
$r_c$ in $\alpha'w+\lambda w'$ allows us to fill in the reverse
order. We obtain the following maximal cones in the region in question.
\[
\begin{array}{c|c|c}
 \text{Order of fillings} & \text{Cones containing }p
                          & \text{Cones avoiding }p\\ \hline
 pab,\ pbc & pacd,\ pcde,\ pbde & abcd,\ bcde\\
 pbc,\ pab & pace,\ pade,\ pbde & abce,\ abde
\end{array}
\]
For the second row, subtract $w'$ from $w$ to obtain
\[
 (\lambda+\alpha')r_c+\mu r_d
 =(\alpha+\lambda')r_a+\mu'r_e+(s-s')p.
\]
Since $s>s'$, this gives one further filling at $pae$,
\[
 \{pace,pade\}\longrightarrow\{pacd,pcde,acde\}.
\]
The cones containing $p$ now agree. Finally, eliminating $p$
in $sw'-s'w$ gives
\[
 (s\lambda'+s'\alpha)r_a+s\mu' r_e
 =(s-s')r_b+(s\alpha'+s'\lambda)r_c+s'\mu r_d.
\]
By Step~1 the two fans differ by the ordinary move
\[
 \{abcd,bcde\}\longleftrightarrow\{abce,abde,acde\}.
\]

\smallskip
\noindent\textit{Step 4. Connected components.}
Identify fans joined by a sequence of ordinary moves.
An ordinary move preserves $K_\Sigma$ and all cones containing $p$.
A filling leaves all previously existing maximal cones avoiding $p$
unchanged.
Suppose that $\Sigma$ and $\Sigma'$ differ by an ordinary move.
If a filling at $pab$ is possible on $\Sigma$, then it is
also possible on $\Sigma'$.
After performing this filling on both fans, the resulting
fans still differ by the same ordinary move.
It follows that fillings are well defined on the resulting
equivalence classes.

Each filling strictly enlarges $K_\Sigma$, so every sequence of
fillings on classes terminates. Any two first fillings from a class
can be performed on the same representative. By Step~3 they can
then be continued to a common class.
Induction on the maximum remaining number of fillings now gives
a unique terminal class for each starting class. Indeed, the two
classes reached after the first step have the same terminal class
as their common continuation.

For each vertex $\Sigma$ of $F(R)$, let $N(\Sigma)$ denote
the unique terminal class obtained from $\Sigma$ by fillings.
By construction, $N(\Sigma)$ is unchanged under ordinary moves.
If $\Sigma'$ is obtained from $\Sigma$ by a filling, then
any sequence of fillings starting from $\Sigma'$ can be
preceded by this filling.
Thus $N(\Sigma)=N(\Sigma')$ by the uniqueness of the terminal
class.
Since every move involving $p$ is a filling in one direction,
$N(\Sigma)$ is constant on each connected component of $F(R)$.

Now suppose that $\widehat T$ and $\widehat T'$ belong to
the same connected component of $F(R)$.
Then
\[
 N(\widehat T)=N(\widehat T').
\]
Since neither $\widehat T$ nor $\widehat T'$ admits a filling
by Step~2, they belong to the same equivalence class.
Hence they can be joined by a sequence of ordinary moves.
By Step~1, this gives a sequence of geometric flips
connecting $T$ and $T'$.
This proves the injectivity of the map
$\pi_0 G(A)\longrightarrow\pi_0 F(R)$.\qed

\begin{proof}[Proof of Corollary~\ref{cor:fs4graph}]
For the set $R$ constructed above, Theorem~\ref{thm:fs4graph}
and Proposition~\ref{prop:projective-fans} show that
$G(A)$ is connected if and only if every fourfold
represented in $F(R)$ can be made projective by finitely many
flips, flops, and anti-flips.
The assertion follows by applying Conjecture~\ref{conj:FS}
in dimension four.
\end{proof}

\appendix
\section{Preliminaries on triangulations and geometric flips}
\label{sec:triangulations}

We follow \cite[\S\S1 and~4.2]{Santos2000} in recalling the notions
used in Sections~\ref{sec:length} and~\ref{sec:fs4graph}
and in our companion paper \cite{FujinoSatoFivefold}.

\subsection{Point configurations and triangulations}
A \emph{point configuration of dimension $d$} is a finite subset
$A\subset\R^k$ whose affine span $\aff(A)$ has dimension $d$.
Put $P=\conv(A)$.
We say that $A$ is in \emph{general position} if any $d+1$ points
of $A$ are affinely independent, and in \emph{convex position} if
every point of $A$ is a vertex of $P$.

\begin{definition}[{\cite[Definition~1.1]{Santos2000}}]\label{def:triangulation}
A \emph{triangulation} of $A$ is a collection $T$ of affinely
independent subsets of $A$ satisfying the following conditions.
\begin{enumerate}[label=\textup{(\roman*)},leftmargin=*]
\item If $S\in T$ and $S'\subseteq S$, then $S'\in T$.
\item For any $S,S'\in T$ we have
$\conv(S)\cap\conv(S')=\conv(S\cap S')$,
where $\conv(\varnothing)=\varnothing$.
\item The union of the simplices $\conv(S)$ for $S\in T$ is $P$.
\end{enumerate}
We say that $T$ is \emph{full} if $\{a\}\in T$ for every $a\in A$.
\end{definition}

If $A$ is in convex position, every triangulation of $A$ is full.
For $d=3$, we also call a triangulation of $A$ a
\emph{tetrahedralization} of $P$ with vertices in $A$.

We identify a simplex with its convex hull when no confusion is
likely. For a simplex $S$ of an abstract simplicial complex $T$,
its \emph{star} and \emph{link} are given by
\[
\begin{aligned}
 \starop_T(S)&=\{S'\in T\mid S\cup S'\in T\},\\
 \linkop_T(S)&=\{S'\in\starop_T(S)\mid S\cap S'=\varnothing\}.
\end{aligned}
\]
A simplicial complex $T$ is \emph{pure of dimension $d$} if each
maximal simplex has $d+1$ vertices. Every triangulation of $A$
has this property. Following \cite[\S1]{Santos2000}, we call a
$(d-1)$-simplex of $T$ a \emph{facet}. If the vertices of $T$
lie in $A$, a facet $S$ is an \emph{interior facet} if $\conv(S)$
meets the relative interior of $P$, and a \emph{boundary facet}
otherwise.

\begin{lemma}[{\cite[Lemma~1.2]{Santos2000}}]\label{lem:triangulation}
Let $T$ be a pure $d$-dimensional abstract simplicial complex
whose simplices are affinely independent subsets of $A$.
Then $T$ is a triangulation of $A$ if and only if the following
two conditions hold.
\begin{enumerate}[label=\textup{(\roman*)},leftmargin=*]
\item For each interior facet $S$ of $T$, $\linkop_T(S)$ has exactly
two vertices, which lie on opposite sides of the hyperplane
$\aff(S)$ in $\aff(A)$.
\item Some point of $P$ belongs to the convex hull of exactly
one maximal simplex of $T$.
\end{enumerate}
\end{lemma}

\subsection{Circuits and geometric bistellar flips}
A \emph{circuit} of $A$ is a minimally affinely dependent subset
$Z\subseteq A$. Its affine dependence is unique up to a nonzero
scalar multiple. After separating the positive and negative coefficients
and normalizing, we obtain
\[
 \sum_{a\in Z_+}\lambda_a a=\sum_{b\in Z_-}\mu_b b,
 \qquad
 \sum_{a\in Z_+}\lambda_a=\sum_{b\in Z_-}\mu_b=1,
 \qquad \lambda_a,\mu_b>0.
\]
The resulting \emph{Radon partition} $Z=Z_+\sqcup Z_-$ is the unique
partition, up to order, for which $\conv(Z_+)$ and $\conv(Z_-)$ meet.
They meet at a single point in the relative interior of each.
The ordered pair $(Z_+,Z_-)$ is called an
\emph{oriented circuit} or a \emph{signed circuit}.

There are exactly two triangulations of $Z$, namely
\[
 T_+(Z)=\{S\subseteq Z\mid Z_+\not\subseteq S\},
 \qquad
 T_-(Z)=\{S\subseteq Z\mid Z_-\not\subseteq S\}.
\]
The maximal simplices of $T_+(Z)$ are the sets $Z\setminus\{a\}$
for $a\in Z_+$, and similarly for $T_-(Z)$.
For two simplicial complexes $T_1$ and $T_2$ on disjoint vertex
sets, their \emph{join} is
\[
 T_1*T_2=\{S_1\cup S_2\mid S_1\in T_1,\ S_2\in T_2\}.
\]

\begin{definition}[{\cite[Definition~1.3]{Santos2000}}]\label{def:geomflip}
Let $T$ be a triangulation of $A$ and let $(Z_+,Z_-)$ be an
oriented circuit of $A$. Assume that
\begin{enumerate}[label=\textup{(\roman*)},leftmargin=*]
\item $T_+(Z)$ is a subcomplex of $T$, and
\item all maximal simplices of $T_+(Z)$ have the same link $L$ in $T$.
\end{enumerate}
Replacing $T_+(Z)*L$ by $T_-(Z)*L$ in $T$ gives another
triangulation $T'$ of $A$. We call this operation a
\emph{geometric bistellar flip}, or simply a \emph{geometric flip},
supported on $(Z_+,Z_-)$.
\end{definition}

The \emph{flip graph} of $A$ has the triangulations of $A$ as its
vertices. Two vertices are joined by an edge if the corresponding
triangulations differ by a geometric flip. We also consider the
induced subgraph on full triangulations, as in
\cite{FujinoSatoFivefold}.

\begin{remark}\label{rem:fliptypes}
If the common link $L$ has $m$ maximal simplices, the flip replaces
$m|Z_+|$ maximal simplices of $T$ by $m|Z_-|$ maximal simplices of $T'$.
If $\dim\aff(Z)=d$, the link condition is automatic and
$L=\{\varnothing\}$, so $m=1$.
\begin{enumerate}[label=\textup{(\roman*)},leftmargin=*]
\item If $d=2$ and $|Z_+|=|Z_-|=2$, the flip exchanges the
diagonals of a convex quadrilateral. Figure~\ref{fig:after-exchange}
illustrates such a flip.
\item If $d=3$ and $(|Z_+|,|Z_-|)=(2,3)$, then $\conv(Z)$ is a
triangular bipyramid. The flip replaces two tetrahedra sharing a
triangle by three sharing an edge. This flip and its inverse are
the $2\leftrightarrow 3$ flips of Section~\ref{sec:fs4graph}.
\item If $|Z_+|=1$, the flip inserts the unique point of $Z_+$
as a vertex. If $|Z_-|=1$, it deletes the unique point of $Z_-$.
Thus a flip from a full triangulation requires $|Z_+|\geq 2$.
It preserves fullness precisely when $|Z_-|\geq 2$ as well.
\end{enumerate}
\end{remark}

\subsection{Regular triangulations}\label{subsec:regular}
A \emph{height function} $\omega\colon A\to\R$ gives a subdivision
of $A$ by projecting the lower faces of
\[
 \conv\{(a,\omega(a))\mid a\in A\}\subset\R^{k+1}
\]
onto $P$. More precisely, its cells are the sets
$\{a\in A\mid \omega(a)=\ell(a)\}$, where $\ell$ runs through
the affine functions on $\aff(A)$ satisfying $\ell(a)\leq\omega(a)$
for all $a\in A$ (see \cite[\S4.2]{Santos2000}).

\begin{definition}\label{def:regular}
A triangulation $T$ of $A$ is \emph{regular} or \emph{coherent}
if it is induced by a height function as above.
Equivalently, there is a continuous convex function $f\colon P\to\R$
which is affine on each maximal simplex of $T$ and bends
strictly across every interior facet.
\end{definition}

Indeed, the lower faces give the graph of such a function $f$.
Conversely, given $f$, take $\omega(a)=f(a)$ at each vertex of $T$
and $\omega(a)>f(a)$ at every unused point of $A$.

Suppose now that $A\subset\Z^d$ spans $\R^d$ affinely. Put
$\sigma=\cone(A\times\{1\})$.
Taking cones over the simplices of $T$ at height one gives a
simplicial subdivision $\Sigma_T$ of $\sigma$.
Conversely, a simplicial subdivision arises in this way if and
only if each of its rays is generated by $(a,1)$ for some $a\in A$.
The triangulation is full precisely when all these rays occur.

As in Section~\ref{subsec:triangulations-fans}, extend $f$ to a
piecewise linear function $h$ on $\sigma$ by setting
\[
 h(tx,t)=t f(x)\qquad (x\in P,\ t\geq 0).
\]
Strict bending across the interior facets of $T$ corresponds to
strict convexity of $h$ on $\Sigma_T$. The strict inequalities
on the vertex heights have rational coefficients. Thus, if $T$ is
regular, we may choose rational heights and, after scaling, assume
that the linear pieces of $h$ are integral.
It follows that $T$ is regular if and only if the toric morphism
$X_{\Sigma_T}\to U_\sigma$ is projective
(see \cite[Theorem~7.2.12]{CLS11}).

\bibliographystyle{amsalpha}
\bibliography{ref}

@book{CLS11,
  author    = {Cox, David A. and Little, John B. and Schenck, Henry K.},
  title     = {Toric varieties},
  series    = {Graduate Studies in Mathematics},
  volume    = {124},
  publisher = {American Mathematical Society},
  address   = {Providence, RI},
  year      = {2011}
}

@article{FujinoSatoMori,
  author  = {Fujino, Osamu and Sato, Hiroshi},
  title   = {Introduction to the toric {Mori} theory},
  journal = {Michigan Math. J.},
  volume  = {52},
  number  = {3},
  year    = {2004},
  pages   = {649--665},
  doi     = {10.1307/mmj/1100623418}
}

@article{FujinoSatoProjectivity,
  author  = {Fujino, Osamu and Sato, Hiroshi},
  title   = {On non-projective complete toric varieties},
  journal = {Exp. Math.},
  year    = {2025},
  note = {Published online.
        \href{https://doi.org/10.1080/10586458.2025.2536032}
        {\mbox{DOI: 10.1080/10586458.2025.2536032}}},
  pages   = {1--28},
  doi     = {10.1080/10586458.2025.2536032},
  url     = {https://arxiv.org/abs/2412.02392}
}

@inproceedings{GaoCTH13,
  author    = {Gao, Mingcen and Cao, Thanh-Tung and Tan, Tiow-Seng and Huang, Zhiyong},
  title     = {Flip-flop: convex hull construction via star-shaped polyhedron in {3D}},
  booktitle = {Proceedings of the ACM SIGGRAPH Symposium on Interactive 3D Graphics and Games},
  publisher = {ACM},
  year      = {2013},
  pages     = {45--54},
  doi       = {10.1145/2448196.2448203}
}

@incollection{KaibelZiegler03,
  author    = {Kaibel, Volker and Ziegler, G{\"u}nter M.},
  title     = {Counting lattice triangulations},
  booktitle = {Surveys in Combinatorics 2003},
  editor    = {Wensley, Christopher D.},
  series    = {London Mathematical Society Lecture Note Series},
  volume    = {307},
  publisher = {Cambridge University Press},
  address   = {Cambridge},
  year      = {2003},
  pages     = {277--307},
  doi       = {10.1017/CBO9781107359970.009},
  url       = {https://arxiv.org/abs/math/0211268}
}

@unpublished{FujinoSatoSevenfold,
  author = {Fujino, Osamu and Sato, Hiroshi},
  title  = {A complete sevenfold without elementary contractions},
  year   = {2026},
  note   = {Preprint}
}

@unpublished{FujinoSatoFivefold,
  author = {Fujino, Osamu and Sato, Hiroshi},
  title  = {A disconnected flip graph for $31$ points in {$\mathbb R^4$} via toric fivefolds},
  year   = {2026},
  note   = {Preprint}
}

@article{Sato05,
  author  = {Sato, Hiroshi},
  title   = {Combinatorial descriptions of toric extremal contractions},
  journal = {Nagoya Math. J.},
  volume  = {180},
  year    = {2005},
  pages   = {111--120},
  doi     = {10.1017/S0027763000009211}
}

@inproceedings{Santos06,
  author    = {Santos, Francisco},
  title     = {Geometric bistellar flips: the setting, the context
               and a construction},
  booktitle = {International Congress of Mathematicians, Vol. III},
  publisher = {Eur. Math. Soc.},
  address   = {Z\"urich},
  year      = {2006},
  pages     = {931--962},
  doi       = {10.4171/022-3/46}
}

@article{WagnerWelzl22,
  author  = {Wagner, Uli and Welzl, Emo},
  title   = {Connectivity of triangulation flip graphs in the plane},
  journal = {Discrete Comput. Geom.},
  volume  = {68},
  number  = {4},
  year    = {2022},
  pages   = {1227--1284},
  doi     = {10.1007/s00454-022-00436-2}
}

@book{DRS10,
  author    = {De Loera, Jes{\'u}s A. and Rambau, J{\"o}rg
               and Santos, Francisco},
  title     = {Triangulations: Structures for Algorithms
               and Applications},
  series    = {Algorithms and Computation in Mathematics},
  volume    = {25},
  publisher = {Springer},
  address   = {Berlin},
  year      = {2010},
  doi       = {10.1007/978-3-642-12971-1}
}

@article{Santos2000,
  author  = {Santos, Francisco},
  title   = {A point set whose space of triangulations is disconnected},
  journal = {J. Amer. Math. Soc.},
  volume  = {13},
  number  = {3},
  year    = {2000},
  pages   = {611--637},
  doi     = {10.1090/S0894-0347-00-00330-1}
}

@misc{FujinoSatoThreefoldCode,
  author       = {Fujino, Osamu and Sato, Hiroshi},
  title        = {Verification code for ``{Projectivization} of complete
                  toric threefolds and flip graphs of tetrahedralizations''},
  howpublished = {Zenodo, version 1.0.2},
  year         = {2026},
  doi          = {10.5281/zenodo.25384101},
  note         = {\href{https://doi.org/10.5281/zenodo.25384101}{DOI: 10.5281/zenodo.25384101}}
}

@misc{Kho26,
  author = {Khoury, Marc},
  title  = {Flip graphs for eight points in three dimensions
            are connected},
  year   = {2026},
  note   = {\href{https://arxiv.org/abs/2609.14797}{arXiv:2609.14797}}
}
\end{document}